\documentclass[11pt,a4paper]{article}
\usepackage[T1]{fontenc}
\usepackage{lmodern}
\usepackage[margin=26mm,includefoot,footskip=7mm]{geometry}
\usepackage{amsmath,amssymb,booktabs,microtype}
\usepackage{tikz}
\usepackage{hyperref}
\hypersetup{
  hidelinks,
  pdftitle={Six longest paths with empty intersection},
  pdfauthor={Ivan Agarsky},
  pdfsubject={Intersections of longest paths in connected graphs},
  pdfkeywords={graph theory, longest paths, vertex intersection}
}
\title{Six longest paths with empty intersection}
\author{Ivan Agarsky}
\date{}

\definecolor{Ink}{HTML}{172F42}
\definecolor{Wire}{HTML}{354F62}
\definecolor{Teal}{HTML}{00736E}
\definecolor{Deep}{HTML}{005E5B}
\definecolor{Mist}{HTML}{E3F5F1}
\definecolor{Ghost}{HTML}{A9B8C2}
\definecolor{Ochre}{HTML}{983910}
\definecolor{Cream}{HTML}{FFF1DC}

\makeatletter
\renewcommand{\@maketitle}{%
  \begin{center}
    {\LARGE\bfseries\color{Ink}\@title\par}
    \vspace{7pt}
    {\large\@author\par}
  \end{center}}
\renewcommand{\section}{\@startsection{section}{1}{\z@}%
  {-2.6ex plus -0.5ex minus -.2ex}{1.2ex plus .2ex}%
  {\normalfont\Large\bfseries\color{Ink}}}
\renewcommand{\subsection}{\@startsection{subsection}{2}{\z@}%
  {-2ex plus -.5ex minus -.2ex}{.9ex plus .2ex}%
  {\normalfont\large\bfseries\color{Ink}}}
\makeatother
\newcommand{\route}[1]{\texttt{#1}}
\newcommand{\PP}{\mathcal P}
\newcommand{\dd}{\mathrm d}
\newcommand{\finish}{\unskip\nobreak\hfill\(\square\)}
\newtheorem{theorem}{Theorem}
\newtheorem{lemma}[theorem]{Lemma}
\newtheorem{corollary}[theorem]{Corollary}
\newcommand{\headingtext}[1]{{\bfseries\color{Ink}#1}}
\newcommand{\lead}[1]{\par\medskip\noindent\headingtext{#1}\enspace\ignorespaces}
\newcounter{recipestep}
\newcommand{\recipestep}[2]{%
  \par\medskip\refstepcounter{recipestep}\label{#1}%
  \noindent{\large\bfseries\color{Ink}\therecipestep.\ #2}\par
  \nobreak\smallskip\noindent\ignorespaces}
\newcommand{\artcaption}[3]{%
  \par\smallskip\refstepcounter{#1}\label{#2}%
  \begingroup\small\noindent
  {\sffamily\bfseries\color{Deep}\csname #1name\endcsname~\csname the#1\endcsname.}%
  \enspace #3\par\endgroup}
\newcommand{\figcap}[2]{\artcaption{figure}{#1}{#2}}
\newcommand{\tabcap}[2]{\artcaption{table}{#1}{#2}}
\newenvironment{plate}{\par\medskip\begingroup\centering}{\par\endgroup}

\def\positions{%
  A/5.65/1.54,B/5.65/3.44,C/1.42/3.44,D/1.42/5.96,%
  E/4.26/0,F/11.85/1.54,G/14.10/4.76,I/14.10/0,%
  J/7.55/1.54,K/7.55/3.44,L/0/2.02,M/9.42/7.38,%
  N/0/7.38,O/4.26/3.44,P/2.84/1.54,Q/11.85/4.76,%
  R/4.26/5.96,S/2.84/4.76}
\def\coreedges{%
  A/B/3/.50,A/J/16/.50,A/P/1/.50,B/K/16/.50,B/O/1/.50,%
  C/D/4/.50,C/L/15/.50,C/P/1/.50,D/N/16/.50,D/R/1/.50,%
  E/I/1/.50,E/L/1/.50,F/I/17/.50,F/J/1/.50,F/Q/1/.50,%
  G/I/2/.50,G/M/1/.50,G/Q/17/.50,J/K/1/.50,L/N/3/.51,%
  M/N/1/.50,O/S/8/.50,P/S/27/.50,Q/S/3/.52,R/S/9/.50,E/O/9/.22}
\def\armdata{K/47/10.5,M/68/-10.5,R/59/10.5}
\def\routeI{KBAJFIGQSOELCDNM}
\def\routeII{KBAJFIGQSPCLNDR}
\def\routeIII{MGQFIEOBKJAPCLNDR}
\def\routeIV{MNDCLEOBKJAPSR}
\def\routeV{MGQFIEOBKJAPSR}
\def\routeVI{MGQFIEOSPCLNDR}

\tikzset{
  wire/.style={draw=Wire,line width=.95pt,line cap=round},
  weight/.style={font=\small\sffamily,inner xsep=2.3pt,inner ysep=1.5pt,
    fill=white,text=Ink},
  site/.style={circle,draw=Wire,line width=.85pt,fill=white,inner sep=0pt,
    minimum size=17pt,font=\small\sffamily,text=Ink},
  terminal/.style={site,draw=Deep,text=Deep,fill=Mist,font=\small\sffamily\bfseries},
  leaf/.style={site,draw=Deep,line width=1pt,fill=Deep,text=white,
    minimum size=19pt,font=\small\sffamily\bfseries},
  bead/.style={circle,minimum size=5.1pt,fill=white,draw=Deep,
    line width=1pt,inner sep=0pt},
  track/.style={draw=Teal,line width=1.9pt,line cap=round},
  bridge/.style={preaction={draw=white,line width=5.1pt}},
  gap/.style={fill=white,text=Deep,inner xsep=1.3pt,inner ysep=0pt},
  quiet/.style={draw=Ghost,line width=.64pt},
  missed/.style={circle,draw=Ochre,line width=.85pt,fill=Cream,
    text=Ochre,minimum size=11.4pt,inner sep=0pt,font=\scriptsize\sffamily\bfseries}
}
\newcommand{\placecore}{%
  \foreach \v/\xx/\yy in \positions {
    \coordinate (\v) at (\xx,\yy);
    \coordinate (\v end) at (\xx+3.46,\yy);
  }}
\newcommand{\drawcore}[1][0]{%
  \placecore
  \foreach \a/\b/\w/\pos in \coreedges {
    \if E\a\if O\b\tikzset{wire/.append style={bridge}}\fi\fi
    \draw[wire] (\a)--(\b);
    \ifnum\w>1
      \path (\a)--(\b) node[weight,pos=\pos]{\w};
    \fi
  }
  \foreach \v in {A,B,C,D,E,F,G,I,J,L,N,O,P,Q,S}{\node[site] at (\v) {\v};}
  \ifnum#1=1 \drawarms\fi
  \foreach \v/\len/\lift in \armdata {
    \draw[draw=Deep,fill=white,line width=.85pt] (\v) circle[radius=11pt];
    \node[terminal] at (\v) {\v};
  }}
\newcommand{\drawarms}{%
  \foreach \v/\len/\lift in \armdata {
    \draw[track] (\v)--(\v end)
      node[bead,pos=.19]{} node[bead,pos=.29]{}
      node[gap,pos=.5] {$\cdots$}
      node[bead,pos=.71]{} node[bead,pos=.81]{}
      node[pos=.5,yshift=\lift pt,font=\small\sffamily\bfseries,text=Deep] {\len\ edges};
    \node[leaf] at (\v end) {\v\textsuperscript{*}};
  }}

\def\markroute#1#2{%
  \expandafter\def\csname visits#1\endcsname{1}%
  \ifx#2.%
    \let\nextpair\relax
  \else
    \expandafter\def\csname uses#1#2\endcsname{1}%
    \expandafter\def\csname uses#2#1\endcsname{1}%
    \def\nextpair{\markroute#2}%
  \fi\nextpair}
\newcommand{\panel}[4]{%
  \begin{minipage}{.48\linewidth}\centering
  {\small\sffamily\bfseries\color{Ink}#1\enspace\textnormal{$#3^*$ to $#4^*$}}\par
  \vspace{3pt}
  \begin{tikzpicture}[x=.469cm,y=-.454cm]
    \useasboundingbox (-.48,-.48) rectangle (14.58,7.86);
    \expandafter\markroute#2.%
    \placecore
    \foreach \a/\b/\w/\pos in \coreedges {
      \ifcsname uses\a\b\endcsname
        \tikzset{part/.style={track}}
      \else
        \tikzset{part/.style={quiet}}
      \fi
      \if E\a\if O\b\tikzset{part/.append style={bridge}}\fi\fi
      \draw[part] (\a)--(\b);
    }
    \foreach \v in {K,M,R}{
      \draw[quiet] (\v)--(\v end);
      \draw[draw=Ghost,fill=white,line width=.7pt] (\v end) circle[radius=2.6pt];
    }
    \foreach \v in {#3,#4}{
      \draw[track] (\v)--(\v end);
      \fill[Deep] (\v end) circle[radius=3.1pt];
    }
    \foreach \v/\xx/\yy in \positions {
      \ifcsname visits\v\endcsname
        \fill[Deep] (\v) circle[radius=2.05pt];
      \else
        \node[missed] at (\v) {\v};
      \fi
    }
  \end{tikzpicture}
  \end{minipage}}

\begin{document}
\maketitle

\renewenvironment{abstract}{\small\noindent\textbf{Abstract.}\enspace\ignorespaces}{\par}
\begin{abstract}
We construct a connected graph on 342 vertices with exactly six longest
paths. Every five share a vertex, but no vertex lies on all six. This
disproves the six-path case of a conjecture of Ekstein, Fujita, Kabela
and Teska. We prove maximality by splitting a weighted graph along a
five-edge cut. Uniform subdivision gives infinitely many examples,
including bipartite graphs. In this family the minimum sum of distances
from a vertex to the six longest paths grows linearly with the number
of vertices.
\end{abstract}

\section{Introduction}\label{question}

Gallai~\cite{gallai} asked whether all longest paths in a connected
graph have a common vertex. In 1969, Walther~\cite{walther} gave a
counterexample. We study the least number of longest paths with empty
intersection.

We consider finite, simple, undirected graphs. A path has no repeated
vertices, and its length is its number of edges. We count a path and its
reverse once. For a connected graph $G$, let $\mathcal L(G)$ be the set
of its longest paths and define
\[
 \mu(G)=\min\left\{|\PP|:\PP\subseteq\mathcal L(G),\
                  \bigcap_{P\in\PP}V(P)=\varnothing\right\}.
\]
Set $\mu(G)=\infty$ if all longest paths share a vertex.

Any two longest paths meet. Otherwise, join them by a shortest
connecting path. At each end take the longer of the two portions of
the longest path there. Together these portions have at least the
length of a longest path, and the connector makes the resulting simple
path longer.

Schmitz's graph~\cite{schmitz} has $\mu=7$; see also
\cite[Section~5]{survey}. Skupie\'n~\cite{skupien} constructed graphs
with $\mu=k$ for each $k\ge7$, as reported in~\cite[Section~1]{ekstein}.
The possibility that every six longest paths meet was discussed
in~\cite[p.~72]{survey} and~\cite[Section~5]{groenland}.
Ekstein, Fujita, Kabela and Teska~\cite[Conjecture~9]{ekstein}
conjectured that in every connected graph any $k$ longest paths share
a vertex for $3\le k\le6$.

\begin{theorem}\label{main}
There is a connected graph $G_1$ on 342 vertices with exactly six
longest paths, each of length 244. Every five have a common vertex
and all six have empty intersection. Thus $\mu(G_1)=6$.
\end{theorem}

Let $\mu^*$ be the minimum of $\mu(G)$ over all connected graphs.
Theorem~\ref{main} improves the previously known upper bound on $\mu^*$
from seven to six. Thus,
\[
  3\le\mu^*\le6.
\]
We give the graph in Section~\ref{construction} and prove the theorem
in Section~\ref{exactly}. Section~\ref{stretching} treats subdivisions
and the distance conjecture of Ekstein et al. The appendices describe
the search and give independent checks.

\newpage
\section{Construction}\label{construction}

Let $\mathcal G$ be the weighted graph on the 18 labelled vertices in
Figure~\ref{core}, excluding the three arms. We call $K,M,R$ its
\emph{terminals}. Replace each edge of weight $w$ by a path of $w$
edges, using distinct new internal vertices for each edge. Attach
paths of lengths 47, 68 and 59 at $K,M,R$, respectively. Each of
these \emph{arms} meets the rest of the graph only at its terminal.
Write $K^*,M^*,R^*$ for their free ends.

\begin{plate}
\begin{tikzpicture}[x=1cm,y=-.93cm]
  \drawcore[1]
\end{tikzpicture}
\end{plate}
\figcap{core}{Construction of $G_1$. Unnumbered core edges have weight
one. The edges $AP$ and $EO$ cross without meeting. Double circles mark
the terminals. The numbers along the arms give their lengths in edges.}

\medskip
The 26 core edges have total weight 176. The resulting graph $G_1$
is connected and has
\[
 |V(G_1)|=18+(176-26)+47+68+59=342,\qquad
 |E(G_1)|=176+47+68+59=350.
\]
A \emph{route} is a simple path in $\mathcal G$ between two distinct
terminals. It may pass through the third terminal. For each route in
Table~\ref{routes}, expand its edges and include the arms at both ends.
Denote the resulting paths by $P_1,\ldots,P_6$.

\begin{plate}
\renewcommand{\arraystretch}{1.11}
\begin{tabular*}{.98\linewidth}{@{\extracolsep{\fill}}r c l r l@{}}
\toprule
\textsf{Row} & \textsf{Ends} & \textsf{Route through $\mathcal G$} &
\textsf{Weight} & \textsf{Vertices missed}\\
\midrule
1 & $K,M$ & \route{\routeI}   & 129 & $P,R$\\
2 & $K,R$ & \route{\routeII}  & 138 & $E,M,O$\\
3 & $M,R$ & \route{\routeIII} & 117 & $S$\\
4 & $M,R$ & \route{\routeIV}  & 117 & $F,G,I,Q$\\
5 & $M,R$ & \route{\routeV}   & 117 & $C,D,L,N$\\
6 & $M,R$ & \route{\routeVI}  & 117 & $A,B,J,K$\\
\bottomrule
\end{tabular*}
\end{plate}
\tabcap{routes}{The six routes, their weights and the core vertices they omit.}

\medskip
The six nonempty sets in the last column partition $V(\mathcal G)$.
For example, $S$ belongs to every route except the third.
Figure~\ref{six} shows the six paths and their omitted vertices.

\newpage
\section{Proof of Theorem~\ref{main}}\label{exactly}

\begin{lemma}\label{tips}
Every longest path in $G_1$ joins two of $K^*,M^*,R^*$.
\end{lemma}
\noindent\textit{Proof.}
The expanded core contains a cycle, so a simple path uses at most
175 of its 176 edges. A path using at most one arm therefore has
length at most $175+68=243$. The paths in Table~\ref{routes} have
length
\[
 47+129+68=47+138+59=68+117+59=244.
\]
An arm meets the core only at its terminal. A simple path that uses
an edge of the arm must therefore have an endpoint on that arm.
A longest path must use two arms and extend to both tips.\finish

\medskip
Add a vertex $H$ to $\mathcal G$ and give $HK,HM,HR$ weights
47, 68, 59, respectively. Call the resulting weighted graph $\mathcal F$.
A path between two tips traverses each core chain it enters in full.
Thus such paths correspond bijectively to simple cycles through $H$
in $\mathcal F$, with length equal to cycle weight. We count each cycle once,
regardless of direction.

\begin{lemma}\label{finite}
Every simple cycle through $H$ in $\mathcal F$ has weight at most 244.
Equality holds precisely for the six cycles obtained by placing $H$
at both ends of the routes in Table~\ref{routes}.
\end{lemma}
\noindent\textit{Proof.}
Separate $\mathcal F$ into the two parts $X$ and $Y$ of Figure~\ref{cut}.
Number the five edges between them as follows:
\[
\begin{array}{c|ccccc}
 i&1&2&3&4&5\\ \hline
 \text{edge}&CP&LE&MG&HK&RS\\
 \text{weight}&1&1&1&47&9
\end{array}
\]
\begin{plate}
\begin{tikzpicture}[x=.97cm,y=.88cm,
  point/.style={site,minimum size=15pt,font=\footnotesize\sffamily},
  port/.style={missed,minimum size=12pt,font=\scriptsize\sffamily\bfseries}]
  \foreach \v/\x/\y in {C/0/1.6,L/0/0,D/1.7/1.6,N/1.7/0,R/3.3/1.6,
    M/3.3/0,H/4.55/.8,A/6.5/0,B/8.2/0,K/8.2/1.6,J/6.5/1.6,
    F/12/1.6,I/12/0,G/13.7/0,Q/13.7/1.6,
    P/6.5/-1.3,O/8.2/-1.3,E/12/-1.3,S/13.7/-1.3}
    \coordinate (\v) at (\x,\y);
  \draw[track] (C)--(D)--(N)--(L)--cycle
    (A)--(B)--(K)--(J)--cycle (F)--(I)--(G)--(Q)--cycle;
  \draw[wire] (D)--(R)--(H)--(M)--(N) (P)--(A) (B)--(O)--(E)--(I)
    (J)--(6.5,2.45)--(12,2.45)--(F)
    (Q)--(14.5,1.6)--(14.5,-1.3)--(S)
    (P)--(6.5,-2.8)--(13.7,-2.8)--(S)
    (O)--(8.2,-2.05)--(12.9,-2.05)--(S);
  \foreach \v in {C,D,N,L,R,M,H,A,B,K,J,F,I,G,Q,P,O,E,S}
    \node[point] at (\v) {\v};
  \foreach \v/\i/\dx/\dy in {C/1/0/.6,L/2/0/-.6,M/3/0/-.6,
    H/4/.65/0,R/5/0/.6,P/1/-.6/0,E/2/.6/0,G/3/0/-.6,
    K/4/.65/0,S/5/-.6/.3}{
    \draw[draw=Ochre,dashed] (\v) ++({.46*\dx},{.46*\dy}) -- ++({.54*\dx},{.54*\dy});
    \node[port] at ([xshift=\dx cm,yshift=\dy cm]\v) {\i};
  }
  \node[font=\large\bfseries,text=Ink] at (2.25,-1.55) {$X$};
  \node[font=\large\bfseries,text=Ink] at (10.1,.8) {$Y$};
\end{tikzpicture}
\end{plate}
\figcap{cut}{The two parts of $\mathcal F$. Join matching numbers to restore the
five cut edges. The three squares are drawn with heavy lines.}

\medskip
A cycle crosses the cut zero, two or four times. With no crossings,
it lies in $X$ and consists of $HM$, $MN$, one of the two $N$--$D$
arcs of the square, $DR$ and $RH$. Its weight is 145 or 151.

With two crossings each side supplies one path. With four, each side
supplies two vertex-disjoint paths pairing the four ends on that side.
Equal pairings give two separate cycles. Different pairings join the
four paths into a single cycle. In both cases the paths in $X$ must
include $H$. An endpoint of an unused cut edge may lie inside a path.

\newpage
\lead{The three squares.}
Each corner has one incident edge outside its square. Mark the corner
if the cycle uses that edge. The weights of the square edges, in the
order indicated and including the closing edge, are
\[
 CDNL:(4,16,3,15),\quad ABKJ:(3,16,1,16),\quad FIGQ:(17,2,17,1).
\]
 The number of marks on each square is even, since every cycle crosses
 its boundary an even number of times.
With two marked corners, use the heavier arc between them, keeping both
 if they tie. Neither of the other corners has an exit used by the
 cycle, so changing the arc preserves the rest of the cycle. With four
 marks each corner needs one edge of the square. The two possibilities
 are the two pairs of opposite edges. With no marks omit the square,
 since it would form a separate cycle.

 The internal edges outside the squares have weight one except for
 \[
  HM:68,\quad HR:59,\quad EO:9,\quad OS:8,\quad PS:27,\quad QS:3.
 \]

\lead{Computing the two sides.}
Write $b_i=1$ if the cycle uses cut edge $i$ and $b_i=0$ otherwise.
Use $[UV]$ for the corresponding indicator of an internal edge.
In the formulas below $\oplus$ denotes addition modulo two. The cycle
uses zero or two edges at each vertex and exactly two at $H$.

In $X$, take both $HM$ and $HR$ if $b_4=0$. If $b_4=1$, try each
of them alone. The edges at $M$ and $R$ then satisfy
\[
 [MN]=[HM]\oplus b_3,\qquad [RD]=[HR]\oplus b_5.
\]
The marks on $C,D,N,L$ are $b_1,[RD],[MN],b_2$, respectively.

In $Y$, try the eight choices of $(a,b,c)=([PA],[BO],[EI])$.
An even number of edges leave each square on the cycle. Applying this
first to $ABKJ$ and then to $FIGQ$ gives
\[
 [JF]=a\oplus b\oplus b_4,\qquad [QS]=[JF]\oplus c\oplus b_3.
\]
The degrees at $E,O,P$ determine the remaining edges:
\[
 [EO]=c\oplus b_2,\qquad [OS]=b\oplus[EO],\qquad [PS]=a\oplus b_1.
\]
At $S$ the ordinary sum $[QS]+[OS]+[PS]+b_5$ must be 0 or 2. The marks on
$A,B,K,J$ are $a,b,b_4,[JF]$ and those on $F,I,G,Q$ are
$[JF],c,b_3,[QS]$. On each side apply the square rule, discard any
choice containing a separate cycle, and add the weights of the used
edges. For four crossings keep the totals for each pairing separately.

\lead{Example: cut edges 1 and 3.}
Both $HM$ and $HR$ are required. Thus $MN$ is absent and $RD$ is
present. Between $C$ and $D$ the arc \route{CLND} weighs 34 and $CD$
weighs 4. The best path in $X$ is \route{CLNDRHM}, of weight
$34+1+59+68=162$. For $Y$ the eight choices give
\[
\begin{array}{c|rrrrrrrr}
 abc&000&001&010&011&100&101&110&111\\ \hline
 \text{maximum}&50&80&75&64&41&77&66&80
\end{array}
\]
For $001$, the edges $PS,SO,OE,EI$ lead from $P$ to $I$.
The heavier $I$--$G$ arc is \route{IFQG}, of weight 35.
This gives \route{PSOEIFQG}, of weight $27+8+9+1+35=80$.
For $111$, replace \route{PSO} by \route{PAJKBO}, also of weight
35. The two choices give rows 6 and 3 of Table~\ref{routes}.

\newpage
\lead{Two crossings.}
Table~\ref{twocut} gives the maxima on each side. Add the cut weight
to the two side maxima. The superscript $(2)$ means that two paths
attain the entry; each other side maximum is unique. The column $abc$
gives the choices attaining the maximum in $Y$.

\begin{plate}
\renewcommand{\arraystretch}{1.12}
\begin{tabular*}{.96\linewidth}{@{\extracolsep{\fill}}c r r r c r c@{}}
\toprule
Edges & Cut weight & $X$ & $Y$ & $abc$ & Total & Rows at 244\\
\midrule
12 & 2 & 136 & 96 & 010 & 234 & --\\
13 & 2 & 162 & $80^{(2)}$ & 001, 111 & 244 & 3, 6\\
14 & 48 & 94 & 102 & 000 & 244 & 2\\
15 & 10 & 148 & 67 & 111 & 225 & --\\
23 & 2 & $147^{(2)}$ & 94 & 110 & 243 & --\\
24 & 48 & 104 & 92 & 000 & 244 & 1\\
25 & 10 & 163 & 71 & 110 & 244 & 4\\
34 & 48 & 83 & 109 & 111 & 240 & --\\
35 & 10 & 127 & 107 & 111 & 244 & 5\\
45 & 56 & 92 & 92 & 111 & 240 & --\\
\bottomrule
\end{tabular*}
\end{plate}
\tabcap{twocut}{Maximum weights for the ten choices of two cut edges.
For example, 13 denotes $CP$ and $MG$.}

\lead{Four crossings.}
For cut edges $i<j<k<l$, list the maxima in the order
$ij\mid kl$, $ik\mid jl$, $il\mid jk$. A dash means that the pairing
is impossible. Choose one entry from each side in different positions.

\begin{plate}
\renewcommand{\arraystretch}{1.15}
\begin{tabular*}{.94\linewidth}{@{\extracolsep{\fill}}c r c c r@{}}
\toprule
Edges & Cut weight & $X$ & $Y$ & Best total\\
\midrule
1234 & 50 & $92,-,68$ & $99,101,92$ & 243\\
1235 & 12 & $150,-,-$ & $67,58,79$ & 241\\
1245 & 58 & $101,-,77$ & $64,43,84$ & 243\\
1345 & 58 & $80,-,103$ & $62,82,93$ & 243\\
2345 & 58 & $95,-,88$ & $83,90,72$ & 243\\
\bottomrule
\end{tabular*}
\end{plate}
\tabcap{fourcut}{Maximum combined weights of two disjoint paths on
each side, followed by the best total for a single cycle.}

\medskip
For example, in row 1345 the entries 103 and 93 both pair $15\mid34$.
Taking both would give two cycles. The best choice in $X$ uses
\route{CLNDR} and \route{MH}; in $Y$ it uses \route{PAJFIEOBK}
and \route{GQS}. The pairings are $15\mid34$ and $14\mid35$, so the
total is $58+103+82=243$.

Only the two-crossing cases 13, 14, 24, 25 and 35 reach 244.
They give $2+1+1+1+1=6$ cycles. The six rows of Table~\ref{routes}
attain that weight, which proves the lemma.\finish

\lead{Proof of Theorem~\ref{main}.}
By Lemmas~\ref{tips} and~\ref{finite}, the paths $P_1,\ldots,P_6$
are exactly the longest paths of $G_1$. Each core vertex is absent
from precisely one of them. A path omitting a core vertex also omits
the interior of each incident chain and any arm attached there.
Thus no vertex lies on all six paths. If we remove $P_i$, every
vertex listed in row $i$ of the last column of Table~\ref{routes}
lies on the other five. Each row lists at least one vertex.\finish

\newpage
\begin{plate}
\panel{1}{\routeI}{K}{M}\hfill\panel{2}{\routeII}{K}{R}\par\vspace{8pt}
\panel{3}{\routeIII}{M}{R}\hfill\panel{4}{\routeIV}{M}{R}\par\vspace{8pt}
\panel{5}{\routeV}{M}{R}\hfill\panel{6}{\routeVI}{M}{R}
\end{plate}
\figcap{six}{The six longest paths, numbered as in Table~\ref{routes}.
The heavy line traces the path. Only the core vertices it misses carry
letters. For example, $S$ lies on every path except path~3.}

\section{Subdivisions and distance}\label{stretching}

\begin{theorem}\label{family}
For every positive integer $t$, replacing each edge of $G_1$ by a
chain of $t$ edges gives a connected graph $G_t$ on $350t-8$ vertices
with exactly six longest paths, each of length $244t$, and $\mu(G_t)=6$.
\end{theorem}
\noindent\textit{Proof.}
The subdivision adds $350(t-1)$ vertices. A path using at most one
arm has length at most $(176t-1)+68t=244t-1$. Every path between two
tips follows whole chains, so its length is multiplied by $t$.
The six paths in Figure~\ref{six} remain the only longest paths.
Their omissions among the original vertices are unchanged. A path
missing an original vertex also misses the interiors of all new
chains incident with it.\finish

\begin{corollary}\label{distance}
For the six longest paths $P_i^{(t)}$ of $G_t$,
\[
 \min_{v\in V(G_t)}\sum_{i=1}^6 \dd(v,P_i^{(t)})
   =t=\frac{|V(G_t)|+8}{350},
\]
where $\dd(v,P)$ is the minimum distance from $v$ to a vertex of $P$.
\end{corollary}

\noindent\textit{Proof.}
Call the vertices of $G_1$ old. A longest path that misses an old
vertex $x$ avoids the interior of every new chain incident with $x$.
Its distance from $x$ is therefore at least $t$. Every old vertex
is missed by some longest path. At $A$ only $P_6^{(t)}$ is missing,
and the chain from $A$ to $P$ reaches it in $t$ steps.

Now let $v$ lie on the chain from $x$ to $y$, at distance $s$ along
the chain from $x$. Choose longest paths $\gamma,\eta$ missing $x,y$,
respectively. Both avoid the chain interior. If $\gamma=\eta$, reaching
this path requires at least $t$ further steps after reaching either end.
Otherwise $\dd(v,\gamma)\ge\min\{s+t,t-s\}=t-s$, and similarly
$\dd(v,\eta)\ge s$. In either case the sum is at least $t$.\finish

The ratio of this minimum to $|V(G_t)|$ tends to $1/350$.
Thus for six paths there is no sublinear upper bound of the kind
proposed in~\cite[Conjecture~10]{ekstein}.

\begin{corollary}
For even $t$, the graph $G_t$ is bipartite.
\end{corollary}
\noindent\textit{Proof.}
Take even $t$. Give all old vertices the same colour and alternate
colours along each new chain.\finish

\section{Concluding remarks}\label{conclusion}
Can five longest paths in a connected graph have empty intersection?
The cases of three and four paths also remain open. A separate question
is to determine the smallest order of a graph with $\mu=6$.

\subsection*{Use of AI}
The author used GPT-6.3 Astra to help develop the proof, prepare the
figures and revise the manuscript.

\medskip
\begingroup\setlength{\parskip}{0pt}

\endgroup

\newpage
\appendix
\section{Finding the six routes}\label{discovery}

We first searched for six routes and then chose their edge lengths.
We tried several graphs, roots and local changes. Steps~\ref{recipe:goal}--%
\ref{recipe:switch} describe the choices that led to Table~\ref{routes}.
The seven moves in Step~\ref{recipe:seed} reconstruct the starting graph
after relabelling. The supplementary program \texttt{find\_routes.py}
repeats the calculation using only these moves, the choice of root and
the square expansion.

\recipestep{recipe:goal}{Start with the known seven-path pattern.}
In Schmitz's example~\cite{schmitz}, seven longest paths each omit a
different one of seven marked vertices. Varying the chain and arm
lengths in that example did not give six paths with empty intersection.
We therefore tried other graphs. We required each core vertex to be
absent from at least one route. In the family we found, each is absent
from exactly one.

\recipestep{recipe:root}{Represent the paths by cycles through a root.}
Identify the tips of the three arms to form a root, as in
Section~\ref{exactly}. Seek six cycles through the root that have no
other common vertex. We will need positive weights that make all six
cycles longest among those through the root.

\medskip
\noindent
\begin{minipage}[c]{.70\linewidth}
\headingtext{Splitting the root.}\enspace
The root $H$ has neighbours $K,M,R$.
A cycle leaving $H$ through $K$ and returning through $M$ opens into
a $K^*$--$M^*$ path when we split $H$ into three separate tips.
The arm lengths in Appendix~\ref{weights} ensure that every longest
path joins two tips.
\end{minipage}\hfill
\begin{minipage}[c]{.28\linewidth}\centering
\begin{tikzpicture}[x=1cm,y=.79cm,
  smallsite/.style={site,minimum size=14pt,font=\footnotesize\sffamily},
  smallleaf/.style={leaf,minimum size=15pt,font=\scriptsize\sffamily\bfseries}]
  \foreach \v/\y in {K/1,M/0,R/-1}{
    \draw[track,line width=1.2pt] (0,\y)--(1.05,0);
    \draw[track,line width=1.2pt] (2.40,\y)--(3.43,\y);
    \node[smallsite] at (0,\y) {\v};
    \node[smallsite] at (2.40,\y) {\v};
    \node[smallleaf] at (3.43,\y) {\v\textsuperscript{*}};
  }
  \node[smallsite,draw=Deep,fill=Mist,text=Deep] at (1.05,0) {H};
  \node[text=Ink,inner sep=0pt] at (1.72,0) {$\to$};
\end{tikzpicture}
\figcap{splitroot}{Splitting $H$.}
\end{minipage}\par
\smallskip
Require the graph to remain connected after deleting $H$. Since any
two longest paths meet, each pair of cycles must meet outside $H$.
We also required the six cycles together to use every edge.

\recipestep{recipe:seed}{Build the 17-vertex starting graph from $K_4$.}
Begin with the complete graph on the four vertices $N,Q,R,S$:
its edges are $NQ$, $NR$, $NS$, $QR$, $QS$ and $RS$.
Use the following operation:
choose two distinct edges, insert a new vertex on each, then join the
two new vertices. Figure~\ref{growcore} shows the first move.

\begin{plate}
\begin{tikzpicture}[x=1cm,y=1cm,
  pt/.style={site,minimum size=15pt,font=\footnotesize\sffamily}]
  \foreach \off/\stage in {0/0,7.5/1}{
    \begin{scope}[xshift=\off cm]
      \foreach \v/\x/\y in {N/0/2,Q/3.2/2,R/3.2/0,S/0/0,P/0/1,K/3.2/1}
        \coordinate (\v) at (\x,\y);
      \draw[wire] (N)--(Q) (S)--(R) (N)--(R);
      \draw[wire,bridge] (Q)--(S);
      \ifnum\stage=0
        \draw[draw=Ochre,line width=1.5pt] (N)--(S) (Q)--(R);
      \else
        \draw[track] (N)--(P)--(S) (Q)--(K)--(R);
        \draw[track,bridge] (P)--(K);
        \foreach \v in {P,K}
          \node[pt,fill=Mist,draw=Deep,text=Deep] at (\v) {\v};
      \fi
      \foreach \v in {N,Q,R,S} \node[pt] at (\v) {\v};
    \end{scope}
  }
  \node[text=Ink] at (5.35,1) {$\longrightarrow$};
\end{tikzpicture}
\end{plate}
\figcap{growcore}{First move: replace $QR$ by $QKR$, replace $NS$ by
$NPS$, and add $KP$. Crossings without a labelled vertex are not
vertices. Each move adds two vertices and three edges.}

\newpage
Apply the seven rows below in order. Each row refers to edges in the
\emph{current} graph; replace them by the two displayed chains and add
the edge in the last column.
\begin{plate}
\small\renewcommand{\arraystretch}{1.12}
\begin{tabular}{@{}r l l c@{}}
\toprule
\textsf{Move} & \textsf{First replacement} &
\textsf{Second replacement} & \textsf{New edge}\\
\midrule
1 & $QR\to QKR$ & $NS\to NPS$ & $KP$\\
2 & $KQ\to KJQ$ & $PS\to PTS$ & $JT$\\
3 & $KR\to KHR$ & $NQ\to NMQ$ & $HM$\\
4 & $MQ\to MGQ$ & $JT\to JOT$ & $GO$\\
5 & $JQ\to JFQ$ & $GO\to GIO$ & $FI$\\
6 & $IO\to IEO$ & $NR\to NLR$ & $EL$\\
7 & $JO\to JAO$ & $KP\to KBP$ & $AB$\\
\bottomrule
\end{tabular}
\end{plate}
\tabcap{seedmoves}{The exact move sequence used by
\texttt{starting\_graph()} in \texttt{find\_routes.py}.}

There are now 18 vertices and 27 edges, with every vertex of degree
three. Contract the edge $ST$: erase $ST$, merge $T$ into $S$, and
replace every other occurrence of $T$ by $S$. The resulting graph has
17 vertices and 26 edges. Only $S$ has degree four. Choose $H$ as its
root; its neighbours are $K,M,R$.

\begin{plate}
\begin{tikzpicture}[x=1cm,y=1cm,
  pt/.style={site,minimum size=15pt,font=\footnotesize\sffamily}]
  \draw[wire] (0,.65)--(1.3,0)--(0,-.65)
              (4.2,.65)--(2.9,0)--(4.2,-.65);
  \draw[draw=Ochre,line width=1.6pt] (1.3,0)--(2.9,0);
  \foreach \v/\x/\y in {Q/0/.65,R/0/-.65,S/1.3/0,T/2.9/0,P/4.2/.65,O/4.2/-.65}
    \node[pt] at (\x,\y) {\v};
  \node[text=Ink] at (5.45,0) {$\longrightarrow$};
  \begin{scope}[xshift=6.7cm]
    \draw[wire] (0,.65)--(1.6,0)--(0,-.65)
                (3.2,.65)--(1.6,0)--(3.2,-.65);
    \foreach \v/\x/\y in {Q/0/.65,R/0/-.65,P/3.2/.65,O/3.2/-.65}
      \node[pt] at (\x,\y) {\v};
    \node[pt,fill=Mist,draw=Deep,text=Deep] at (1.6,0) {S};
  \end{scope}
\end{tikzpicture}
\end{plate}
\figcap{contractseed}{Contract $ST$ and keep the name $S$. The two
degree-three vertices become one degree-four vertex with neighbours
$P,Q,R,O$. Other edges are unchanged and omitted from this local view.}

\lead{Edge list after contraction.}
\[
\begin{gathered}
AB,\ AJ,\ AO,\ BK,\ BP,\ EI,\ EL,\ EO,\ FI,\ FJ,\ FQ,\ GI,\ GM,\\
GQ,\ HK,\ HM,\ HR,\ JK,\ LN,\ LR,\ MN,\ NP,\ OS,\ PS,\ QS,\ RS.
\end{gathered}
\]
Figure~\ref{seed} shows the graph and the six routes found in
Step~\ref{recipe:select}.

\begin{plate}
\begin{minipage}[c]{.575\linewidth}\centering
\begin{tikzpicture}[x=.94cm,y=-.84cm,
  start/.style={site,minimum size=14pt,font=\footnotesize\sffamily}]
  \foreach \v/\x/\y in {
    E/2.65/0,I/8.60/0,L/0/1.05,O/2.65/1.05,A/3.82/1.05,J/5/1.05,
    F/7.42/1.05,P/1.87/2.20,B/3.82/2.20,K/5/2.20,S/2.65/3.28,
    Q/7.42/3.28,G/8.60/3.28,R/2.65/4.39,H/5/4.39,N/0/5.45,M/6.27/5.45}
    \coordinate (\v) at (\x,\y);
  \foreach \u/\v in {A/B,A/J,A/O,B/K,B/P,E/I,E/L,E/O,F/I,F/J,F/Q,
                      G/I,G/M,G/Q,H/M,H/R,J/K,L/N,M/N,P/S,Q/S,R/S}
    \draw[wire] (\u)--(\v);
  \draw[wire,bridge] (O)--(S);
  \draw[wire,bridge] (H)--(K);
  \draw[wire] (L)--(R);
  \draw[wire,bridge] (N)--(P);
  \foreach \v in {A,B,E,F,G,I,J,K,L,M,N,O,P,Q,R,S}
    \node[start] at (\v) {\v};
  \node[start,fill=Deep,draw=Deep,text=white] at (H) {H};
\end{tikzpicture}
\end{minipage}\hfill
\begin{minipage}[c]{.41\linewidth}\centering
\small\renewcommand{\arraystretch}{1.2}
\begin{tabular}{@{}r@{\quad}l@{\quad}l@{}}
\toprule
\textsf{Row} & \textsf{Route} & \textsf{Misses}\\
\midrule
1 & \route{KBAJFIGQSOELNM}  & $P,R$\\
2 & \route{KBAJFIGQSPNLR}   & $E,M,O$\\
3 & \route{MGQFIEOAJKBPNLR} & $S$\\
4 & \route{MNLEOAJKBPSR}    & $F,G,I,Q$\\
5 & \route{MGQFIEOAJKBPSR}  & $L,N$\\
6 & \route{MGQFIEOSPNLR}    & $A,B,J,K$\\
\bottomrule
\end{tabular}
\end{minipage}
\end{plate}
\figcap{seed}{Each row gives a cycle through $H$. Put $H$ at both ends
of the route. For example, row~1 starts with $HK$ and ends with $MH$.}

\newpage
\recipestep{recipe:select}{List the cycles and choose six of them.}
Delete $H$. Between each pair of its neighbours, extend routes through
unvisited vertices until the destination is reached; the third terminal
may occur inside. Restore $H$ at both ends and count reversals once.
The counts are 159 for $K,M$, 169 for $K,R$ and 138 for $M,R$:
466 rooted cycles in total.

\lead{First discard incompatible pairs.}
For each chosen pair, look for two rooted cycles using every edge at
least as often and some edge more often. Positive weights would make
their total exceed $2L$ if both inputs had maximum weight $L$.
This \emph{improving exchange} rejects the pair for every positive
weighting. Apply the same test to groups of three and four cycles.
Replacement cycles may repeat.

\lead{Choose the cycles recursively.}
Keep two sets: the edges still unused and the nonroot vertices still
common to the chosen cycles. For each new cycle, remove its edges from
the first set and its omitted vertices from the second. For example,
row~3 of Figure~\ref{seed} removes $HM$ and $HR$ among other edges,
and removes only $S$ from the vertex set.

Only 71 cycles miss $S$. We tried each of these as our first cycle.
After each choice, we ruled out any cycle that failed the pair test
with a cycle already chosen. Choose the edge or vertex that can be
removed by the fewest remaining cycles. Try each such cycle in turn.

If no cycle can remove an entry, or either set is still nonempty after
six choices, undo the last choice. When both sets are empty, test every
triple in the selected family for an improving exchange.

\lead{Result.}
Only the six rows in Figure~\ref{seed} satisfy both conditions and
pass the pair and triple tests. An exchange involving four cycles
rules out this family. We tried local changes to this graph and three
others that had passed the pair and triple tests.

\recipestep{recipe:square}{Replace the adjacent vertices $L,N$ by a square.}
Attach one of the four outside neighbours to each corner. We tried
all three cyclic orders up to reversal. For the order in
Figure~\ref{square}, keep $LN$,
erase $LR$ and $NP$, add new vertices $C,D$, and add
$LC,CD,DN,CP,DR$.

\begin{plate}
\begin{tikzpicture}[x=1cm,y=1cm,
  pt/.style={site,minimum size=14pt,font=\footnotesize\sffamily},
  old/.style={draw=Ochre,line width=1.45pt}]
  \foreach \off/\stage in {0/0,8.1/1}{
    \begin{scope}[xshift=\off cm]
      \foreach \v/\x/\y in {E/0/1.28,M/0/0,P/5.8/1.28,R/5.8/0,
                            L/1.88/1.28,N/1.88/0,C/3.92/1.28,D/3.92/0}
        \coordinate (\v) at (\x,\y);
      \draw[wire] (E)--(L)--(N)--(M);
      \ifnum\stage=0
        \draw[old] (L)--(R);
        \draw[old,bridge] (N)--(P);
      \else
        \draw[track,line width=1.45pt] (L)--(C)--(D)--(N) (C)--(P) (D)--(R);
        \foreach \v in {C,D} \node[pt,draw=Deep,text=Deep,fill=Mist] at (\v) {\v};
      \fi
      \foreach \v in {E,M,P,R,L,N} \node[pt] at (\v) {\v};
    \end{scope}
  }
  \node[text=Ink] at (6.95,.64) {$\longrightarrow$};
\end{tikzpicture}
\end{plate}
\figcap{square}{Keep $LN$. Erase $LR$ and $NP$. Add the two new
vertices $C,D$ and the five heavy edges on the right.}

\medskip
The graph now has 19 vertices and 29 edges. Repeat
Step~\ref{recipe:select}. Of the 842 cycles through $H$,
only 120 miss $S$, so we began by choosing one of these. Two families
passed the pair test. They differed only in row~1: one used $LN$,
the other $LCDN$. Only the latter passed the triple test.

The surviving family can also be obtained by the following substitutions
in Figure~\ref{seed}. Row~5 stays unchanged.
\begin{plate}
\begin{tabular*}{.93\linewidth}{@{\extracolsep{\fill}}c c c@{}}
\textsf{Row 1} & \textsf{Row 4} & \textsf{Rows 2, 3 and 6}\\[2pt]
\route{ELNM} $\to$ \route{ELCDNM} &
\route{MNLE} $\to$ \route{MNDCLE} &
\route{PNLR} $\to$ \route{PCLNDR}
\end{tabular*}
\end{plate}

\newpage
\recipestep{recipe:obstruction}{Check the exchange involving four cycles.}
Take rows 1, 2, 4 and 6 as they now stand. Compare them with the
four routes on the right below. Close every route through $H$.
\begin{plate}
\renewcommand{\arraystretch}{1.05}
\begin{tabular}{@{}r l@{\hspace{15mm}}l@{}}
\toprule
 & \textsf{Before the last change} & \textsf{Four replacements}\\
\midrule
1 & \route{KBAJFIGQSOELCDNM} & \route{MNDCLEOABKJFIGQSR}\\
2 & \route{KBAJFIGQSPCLNDR}  & \route{KBPSQGIFJAOELCDNM}\\
4 & \route{MNDCLEOAJKBPSR}   & \route{KBAJFQGIEOSPCLNDR}\\
6 & \route{MGQFIEOSPCLNDR}   & \route{MGIFJAOSPCLNDR}\\
\bottomrule
\end{tabular}
\end{plate}

\medskip
Count $AO$ first. It occurs once on the left and three times on the
right. We also gain two copies each of $FJ$ and $GI$. Every other
edge occurs equally often on both sides. So these four cycles
cannot all have maximum weight under any positive weighting. In symbols,
the replacement total minus the original total is
\[
  2w_{AO}+2w_{FJ}+2w_{GI}>0.
\]
We therefore looked for a way to remove $AO$ while keeping the same
vertices in each route.

\noindent\begin{minipage}{\linewidth}
\recipestep{recipe:switch}{Switch $AO,BP$ to $BO,AP$ and retest.}
The edges $AO$ and $BP$ occur together in rows 3, 4 and 5 and
nowhere else. In each of these rows reverse the four letters between
$O$ and $P$ as in Figure~\ref{switch}. This preserves the set of
vertices in every row.

\begin{plate}
\begin{tikzpicture}[x=1cm,y=1cm,
 pt/.style={site,minimum size=14pt,font=\footnotesize\sffamily},
 old/.style={draw=Ochre,line width=1.45pt},
 route label/.style={font=\small\ttfamily,inner sep=0pt}]
 \foreach \off/\stage in {0/0,8.1/1}{
   \begin{scope}[xshift=\off cm]
     \foreach \v/\x/\y in {P/.82/1.19,O/.82/0,A/3.05/1.19,B/3.05/0,
                            J/5.03/1.19,K/5.03/0}
       \coordinate (\v) at (\x,\y);
     \draw[quiet] (A)--(B);
     \ifnum\stage=0
       \draw[old] (P)--(B)--(K)--(J)--(A);
       \draw[old,bridge] (O)--(A);
       \node[route label,text=Ochre] at (2.92,-.62) {OAJKBP};
     \else
       \draw[track,line width=1.45pt] (O)--(B)--(K)--(J)--(A)--(P);
       \node[route label,text=Deep] at (2.92,-.62) {OBKJAP};
     \fi
     \foreach \v in {A,B,J,K,O,P} \node[pt] at (\v) {\v};
   \end{scope}
 }
 \node[text=Ink] at (6.95,.6) {$\longrightarrow$};
\end{tikzpicture}
\end{plate}
\figcap{switch}{Trace the heavy line from $O$ to $P$. The four
letters between them occur in reverse order. The edge $AB$ stays
in the graph for rows 1 and 2.}
\end{minipage}

\medskip
For example, Step~\ref{recipe:square} changed the end of row~3 from
\route{PNLR} to \route{PCLNDR}. Now replace \route{OAJKBP} by
\route{OBKJAP}, giving
\route{MGQFIEOBKJAPCLNDR}. It still misses only $S$.

We tried switching each of the 26 pairs of disjoint
edges used by exactly the same rows. Three switches passed all three
tests and gave the same six routes up to renaming the vertices.

\lead{Result.}
There are now 853 simple cycles through $H$. After deleting $H$,
the six routes in Table~\ref{routes} form the 18-vertex, 26-edge
core $\mathcal G$. Appendix~\ref{weights} gives the length calculation.

Run \texttt{python find\_routes.py} in the supplementary directory
to reproduce these counts:
\begin{plate}
\small\renewcommand{\arraystretch}{1.12}
\begin{tabular}{@{}l r r r@{}}
\toprule
\textsf{Stage} & \textsf{Rooted cycles} &
\textsf{After pairs} & \textsf{After triples}\\
\midrule
17-vertex starting graph & 466 & 1 family & 1 family\\
19-vertex square expansion & 842 & 2 families & 1 family\\
\bottomrule
\end{tabular}
\end{plate}
\newpage
\section{Choosing the lengths}\label{weights}

The input consists of the six vertex sequences from Step~\ref{recipe:switch}.

\recipestep{recipe:variables}{Turn the six routes into a system of inequalities.}
Join two vertices whenever their letters occur consecutively in a
route. This recovers all 26 edges of $\mathcal G$. The three possible
endpoints are $K,M,R$; introduce one arm at each.

Choose a positive integer $w_e$ for each core edge and a positive
integer $a_X$ for each arm, $X\in\{K,M,R\}$. Let $L$ be the desired
common length. Enumerate \emph{all} simple core routes between distinct
terminals. There are
$303+317+233=853$. For a route $\gamma$ from $X$ to $Y$, write
\[
  \ell(\gamma)=a_X+\sum_{e\in E(\gamma)}w_e+a_Y,
  \qquad W=\sum_{e\in E(\mathcal G)}w_e.
\]
Add the following constraints:
\[
 \begin{aligned}
  \ell(\gamma)&=L      &&\text{for the six rows of Table~\ref{routes},}\\
  \ell(\gamma)&\le L-1 &&\text{for the other 847 routes,}\\
  W+a_X&\le L          &&\text{for each of }X=K,M,R.
 \end{aligned}
\]
The first line makes our six paths tie. The second prevents additional
two-arm paths from tying. The third controls every path with at most
one arm: such a path misses at least one edge of the core cycle
$A,B,K,J,A$, so it has at most $W-1+a_X\le L-1$ edges.

\lead{Choice of constraints.}
An earlier choice of lengths gave a graph on 192 vertices with 25
longest paths. We added the strict bound on the other 847 routes
and the bound for paths using at most one arm to obtain exactly six
longest paths.

\recipestep{recipe:solve}{Solve the integer program and check the lengths.}
Minimize $W+a_K+a_M+a_R$, the total number of edges after expansion,
subject to Step~\ref{recipe:variables}. This is an integer program.
From the supplementary directory, run
\begin{quote}\ttfamily
python choose\_weights.py
\end{quote}
with \texttt{highspy} installed as described in \texttt{README.txt}.
The script takes the six route strings as its only graph data and
returns the core weights in Figure~\ref{core}, together with
\[
  W=176,\qquad (a_K,a_M,a_R)=(47,68,59),\qquad L=244.
\]
Recompute all 853 route totals using integer addition. Exactly the six
chosen routes reach 244; the largest other two-arm total is 243.
Also check $176+47$, $176+68$ and $176+59$ are all at most 244.
The proof in Section~\ref{exactly} uses only the resulting lengths.

\newpage
\lead{An equality fixing the weight of $PS$.}
Rows 3 and 5 agree from $M$ to $P$ and use the same two arms.
The two routes from $P$ to $R$ in Figure~\ref{choices} must therefore
tie. Write $w_{XY}$ for the weight of the edge $XY$.
Cancelling everything the paths have in common leaves
\[
  w_{PS}+w_{SR}=w_{PC}+w_{CL}+w_{LN}+w_{ND}+w_{DR}.
\]
The other six weights in Figure~\ref{core} give
$w_{PS}=1+15+3+16+1-9=27$.

\begin{plate}
\begin{tikzpicture}[x=1.015cm,y=1cm,
  letter/.style={site,minimum size=13.4pt,font=\footnotesize\sffamily},
  cost/.style={weight,font=\footnotesize\sffamily,inner xsep=1.1pt},
  sum/.style={font=\small\sffamily\bfseries,inner sep=0pt},
  heading/.style={font=\small\sffamily\bfseries,text=Ink}]
  \node[heading] at (3.4,.62) {Rows 3 and 5 must tie};
  \node[heading] at (11.4,.62) {Row 2 and an alternative};
  \foreach \x/\y/\n/\letters/\costs/\answer/\col in {
    0/0/5/{P,C,L,N,D,R}/{1,15,3,16,1}/36/Deep,
    0/-.81/2/{P,S,R}/{27,9}/36/Deep,
    8/0/4/{F,I,G,Q,S}/{17,2,17,3}/39/Deep,
    8/-.81/6/{F,Q,G,I,E,O,S}/{1,17,2,1,9,8}/38/Ochre}{
      \begin{scope}[shift={(\x,\y)}]
        \draw[draw=\col,line width=1.1pt] (0,0)--(6,0);
        \foreach \v [count=\i from 0] in \letters
          \node[letter,draw=\col] at ({6*\i/\n},0) {\v};
        \foreach \w [count=\i] in \costs
          \node[cost] at ({6*(\i-.5)/\n},0) {\w};
        \node[sum,text=\col] at (6.70,0) {\answer};
      \end{scope}
  }
\end{tikzpicture}
\end{plate}
\figcap{choices}{Each pair shows only the parts where the two routes
differ. The bold numbers give the weight of each part.}

\lead{A strict inequality for row 2.}
On the right of Figure~\ref{choices}, we replace \route{FIGQS} in row~2
by \route{FQGIEOS} without repeating a vertex. The new route must be
at least one edge shorter. Cancelling the
common edges $IG$ and $GQ$ gives
\[
  w_{FI}+w_{QS}\ \ge\ w_{FQ}+w_{IE}+w_{EO}+w_{OS}+1.
\]
Both sides equal 20. The new route is one edge shorter.

\recipestep{recipe:verify}{Expand the chains and verify the ordinary graph.}
Replace every core edge $e=XY$ by a chain of $w_e$ unit edges.
Give different chains distinct internal vertices. Attach chains of
47, 68 and 59 edges at $K,M,R$, ending at the separate leaves
$K^*,M^*,R^*$, as in Figure~\ref{core}.

\lead{Graph size.}
The graph has
\[
  |E|=176+47+68+59=350,\qquad
  |V|=18+(176-26)+47+68+59=342.
\]
\section{Independent verification}\label{app}
The supplementary file \texttt{graph342.txt} contains the entire edge
list. Both checkers enumerate simple paths between all unordered pairs
of vertices and retain all ties for maximum length. Run either
\texttt{check\_networkx.py} or \texttt{check\_igraph.py} from the
supplementary directory. The expected output is:
\begin{plate}
\small\renewcommand{\arraystretch}{1.12}
\begin{tabular}{@{}l r@{}}
\toprule
\textsf{Quantity} & \textsf{Value}\\
\midrule
Vertices / edges & $342\ /\ 350$\\
Nontrivial simple paths, up to reversal & $13\,686\,559$\\
Maximum path length / number of maximizers & $244\ /\ 6$\\
Vertices common to all six & $0$\\
Five-path intersection sizes, sorted & $1,33,34,36,61,79$\\
\bottomrule
\end{tabular}
\end{plate}
The program \texttt{lemma.py} also checks the three terminal pairs
directly on $\mathcal G$. The supplementary \texttt{README.txt}
gives the commands and software versions.


\begin{thebibliography}{7}\label{sources}
\addcontentsline{toc}{section}{References}
\setlength{\itemsep}{5pt}
\bibitem{ekstein} J. Ekstein, S. Fujita, A. Kabela and J. Teska.
\href{https://doi.org/10.1016/j.disc.2017.09.029}{Bounding the distance among longest paths in a connected graph}.
\emph{Discrete Math.} \textbf{341} (2018), 1155--1159.
Numbering follows \href{https://arxiv.org/pdf/1607.08850v2#page=7}{arXiv:1607.08850v2}.
\bibitem{gallai} T. Gallai. \href{https://real-eod.mtak.hu/14547/1/AkademiaiKiado_007037.pdf#page=366}{Problem~4}.
In P. Erd\H{o}s and G. Katona (eds.), \emph{Theory of Graphs}
(Proc. Colloq., Tihany, 1966), Akad\'emiai Kiad\'o, Budapest, 1968, p.~362.
\bibitem{groenland} C. Groenland, S. Longbrake, R. Steiner, J. Turcotte and L. Yepremyan.
\href{https://doi.org/10.1112/blms.70134}{Longest cycles in vertex-transitive and highly connected graphs}.
\emph{Bull. Lond. Math. Soc.} \textbf{57} (2025), 2975--2990.
See \href{https://arxiv.org/pdf/2408.04618v2#page=12}{arXiv:2408.04618v2, p.~12}.
\bibitem{schmitz} W. Schmitz.
\href{https://www.numdam.org/article/RSMUP_1975__53__97_0.pdf#page=3}{\"Uber l\"angste Wege und Kreise in Graphen}.
\emph{Rend. Sem. Mat. Univ. Padova} \textbf{53} (1975), 97--103.
\bibitem{survey} A. Shabbir, C. T. Zamfirescu and T. I. Zamfirescu.
\href{https://ejgta.org/index.php/ejgta/article/download/19/6#page=17}{Intersecting longest paths and longest cycles: A survey}.
\emph{Electron. J. Graph Theory Appl.} \textbf{1} (2013), 56--76.
\bibitem{skupien} Z. Skupie\'n.
\href{https://doi.org/10.1017/S0963548300002170}{Smallest sets of longest paths with empty intersection}.
\emph{Combin. Probab. Comput.} \textbf{5} (1996), 429--436.
\bibitem{walther} H. Walther.
\href{https://doi.org/10.1016/S0021-9800(69)80098-0}{\"Uber die Nichtexistenz eines Knotenpunktes, durch den alle l\"angsten Wege eines Graphen gehen}.
\emph{J. Combin. Theory} \textbf{6} (1969), 1--6.
\end{thebibliography}
\end{document}